\documentclass[11pt,a4paper]{amsart}
\usepackage[a4paper,top=3cm,bottom=2.5cm,left=3cm,right=3cm]{geometry}
\usepackage[T1]{fontenc}
\usepackage{lmodern}
\usepackage{amsmath,amssymb,amsthm,mathtools}
\usepackage{enumitem}
\usepackage[expansion=false]{microtype}
\usepackage{xcolor}
\usepackage[colorlinks=true,linkcolor=blue,citecolor=blue,urlcolor=blue]{hyperref}
\usepackage{bookmark}
\newtheorem{theorem}{Theorem}[section]
\newtheorem{corollary}[theorem]{Corollary}
\newtheorem{lemma}[theorem]{Lemma}
\newtheorem{proposition}[theorem]{Proposition}
\numberwithin{equation}{section}
\newtheorem{remark}[theorem]{Remark}

\newcommand{\wt}{\widetilde}

\newcommand{\m}{\mathfrak{m}}

\newcommand{\ZZ}{\mathbb{Z}}

\newcommand{\QQ}{\mathbb{Q}}

\newcommand{\CC}{\mathbb{C}}
\newcommand{\A}{\mathbb{A}}
\newcommand{\PP}{\mathbb{P}}

\newcommand{\p}{\mathfrak{p}}

\newcommand{\q}{\mathfrak{q}}

\newcommand{\reg}{\mathrm{reg}}
\newcommand{\codim}{\mathrm{codim}}

\newcommand{\Frac}{\mathrm{Frac}}

\newcommand{\loc}{\mathrm{loc}}

\DeclareMathOperator{\Gal}{Gal}
\DeclareMathOperator{\Aut}{Aut}

\DeclareMathOperator{\im}{im}

\DeclareMathOperator{\Tor}{Tor}
\DeclareMathOperator{\Proj}{Proj}

\DeclareMathOperator{\Spec}{Spec}

\newcommand{\cY}{\mathcal{Y}}

\newcommand{\cE}{\mathcal{E}}

\newcommand{\cN}{\mathcal{N}}

\newcommand{\cO}{\mathcal{O}}

\newcommand{\GL}{\mathrm{GL}}

\DeclareMathOperator{\id}{id}

\newcommand{\ulim}{\mathop{\mathrm{ulim}}\limits}
\newcommand{\stag}[1]{\href{https://stacks.math.columbia.edu/tag/#1}{#1}}
\newcommand{\stacks}[1]{\cite[Tag~\stag{#1}]{Stacks}}
\setlist[enumerate,1]{label=\textup{(\alph*)},leftmargin=*,itemsep=2pt,beginpenalty=10000}
\title[Local structure of finite morphisms]{Local structure of finite morphisms \\ from smooth varieties}

\author[Zhiyu Liu]{Zhiyu Liu}
\address{\parbox{0.9\textwidth}{Department of Mathematics, Princeton University\\[1pt] Princeton, NJ 08544, USA
\vspace{1mm}}}
\email{zl3301@princeton.edu}
\urladdr{\url{https://sites.google.com/view/zhiyuliu}}

\begin{document}
\begin{abstract}
Let $f\colon X\to Y$ be a finite surjective morphism of integral locally Noetherian schemes with $X$ regular and $Y$ normal. Assume that $\mathrm{deg}(f)$ is invertible on $Y$. We show that \'etale locally, $f$ can be factored as a composition of a finite flat morphism with the quotient morphism of a regular scheme by a nice finite group. A key ingredient is a criterion for the regularity of invariant rings, which generalizes the Chevalley--Shephard--Todd theorem.

As applications:

(1) we characterize normal projective varieties admitting a surjective morphism from projective space,

(2) we study the local structure of equidimensional morphisms, 

(3) we prove a generalization of a conjecture of Andreatta--Wi\'sniewski on the smoothness of bases of Fano-type fibrations, and

(4) we prove the Russian conjecture on the cofreeness of equidimensional representations in full generality.
\end{abstract}

\maketitle
\vspace{-1em}

\linespread{1.16}\selectfont
\section{Introduction}

Throughout this paper, a variety over a field $k$ is an integral scheme of finite type over $k$. A $k$-variety $X$ has \emph{quotient singularities} if, \'etale locally, $X\simeq V/G$ for a smooth $k$-variety $V$ and a finite group $G$ acting on $V$. We say that $X$ has \emph{tame quotient singularities} if the groups $G$ can be chosen such that $|G|\in k^\times$.

In particular, if a complex variety $X$ has quotient singularities, then \'etale locally, $X$ admits a finite surjective morphism from a smooth variety. There is a classical conjecture concerning the converse (cf.~\cite[Conjecture~2.24.1]{Kollar} and \cite[Question~2]{Gurjar}). More precisely, if $f\colon X\to Y$ is a finite surjective morphism of complex varieties with $X$ smooth and $Y$ normal, then the conjecture predicts that $Y$ has quotient singularities.

Our first result confirms a generalized version of this conjecture.

\begin{theorem}\label{thm:main}
Let $f\colon X\to Y$ be a finite surjective morphism of normal varieties over a field $k$. If $X$ has tame quotient singularities and $\deg(f)\in k^{\times}$, then $Y$ also has tame quotient singularities.
\end{theorem}

We deduce Theorem~\ref{thm:main} from the following local structure theorem, which also holds in mixed characteristic.

\begin{theorem}\label{thm:scheme}
Let $f\colon X\to Y$ be a finite surjective morphism of integral locally Noetherian schemes with $X$ regular and $Y$ normal. Assume that $\deg(f)$ is invertible on $Y$. Then every geometric point of $Y$ admits an affine \'etale neighborhood $U\to Y$ and a factorization
\[X\times_Y U\xrightarrow{g}V\xrightarrow{q}U\]
such that
\begin{enumerate}
\item $V$ is regular and integral, and $g$ is finite flat of degree $r$,
\item $q$ is the quotient by a faithful action of a finite group $G$ with $r\,|G|=\deg(f)$.
\end{enumerate}
\end{theorem}

We also have a complex analytic version of Theorem~\ref{thm:main}. Following \cite[Definition~1.1.4]{BM}, a normal complex space is \emph{nearly smooth} if it locally admits a proper finite surjective holomorphic map from a connected complex manifold.

\begin{theorem}\label{thm:analytic}
A normal complex space $X$ is nearly smooth if and only if for every $x\in X$ there is a finite subgroup $G\subseteq\GL_d(\CC)$ and an isomorphism of analytic germs $(X,x)\simeq(\CC^d/G,\bar 0)$.
\end{theorem}

\begin{remark}
\emph{By Lemma~\ref{lem:quasi}, we can choose all the groups above acting freely in codimension one.}
\end{remark}

\subsection{Regularity of invariant rings}

A key ingredient in the proof of Theorem~\ref{thm:scheme} is a generalization of the Chevalley--Shephard--Todd theorem \cite{ST54,Che55}. We first recall the following form due to Serre.

\begin{theorem}[{Chevalley--Shephard--Todd, \cite[Th\'eor\`eme~$1'$]{Serre68}}]\label{thm:cst}
Let $k$ be an algebraically closed field and let $G\subseteq\GL_n(k)$ be a finite subgroup with $|G|\in k^\times$ acting linearly on $k[[x_1,\ldots,x_n]]$. Then $k[[x_1,\ldots,x_n]]^G$ is regular if and only if $G$ is generated by pseudo-reflections.
\end{theorem}

In particular, if $H_1,\ldots,H_s$ are subgroups generating $G$ and each $k[[x_1,\ldots,x_n]]^{H_i}$ is regular, then by Theorem~\ref{thm:cst}, each $H_i$ is generated by pseudo-reflections. Hence, so is $G$. Applying Theorem~\ref{thm:cst} once more, we see that in this case 
\[k[[x_1,\ldots,x_n]]^{H_i}\text{ is regular for every }i\quad\Longrightarrow\quad k[[x_1,\ldots,x_n]]^G \text{ is regular}.\]

The following criterion shows that this implication holds for more general domains.

\begin{proposition}[{Generalized Chevalley--Shephard--Todd, Proposition~\ref{prop:join}}]
Let $R$ be a strictly henselian Noetherian local domain with residue field $k$. Let $T$ be a domain finite over $R$ and $G$ a finite group acting on $T$ with $T^G=R$. Suppose that $H_1,\ldots,H_s$ are subgroups of $G$ such that
\begin{enumerate}
\item $G=\langle H_1,\ldots,H_s\rangle$ and $[G:H_1]\in R^\times$, and
\item $T^{H_i}$ is regular for each $i$.
\end{enumerate}
Then $R$ is regular.
\end{proposition}

We emphasize that neither the regularity nor the Cohen--Macaulayness of $T$ is required. Moreover, we only assume that $[G:H_1]$ is invertible in $R$, even when $|G|$ is not. See Remark~\ref{rmk:simple-proof} for a simplification when $T$ is Cohen--Macaulay.

Proposition~\ref{prop:join} recovers the ``if'' direction of Theorem~\ref{thm:cst}. Indeed, for a pseudo-reflection $\sigma$ of order $e$ and $T=k[[x_1,\ldots,x_n]]$, we have $T^{\langle\sigma\rangle}=k[[x_1^e,x_2,\ldots,x_n]]$ in suitable linear coordinates. Thus, if pseudo-reflections $\sigma_1,\ldots,\sigma_s$ generate $G$, we may take $H_i=\langle\sigma_i\rangle$ in Proposition~\ref{prop:join}.

\subsection{Images of projective spaces}

Our results have several interesting consequences.

First, we characterize the image of a surjective morphism from a projective space, generalizing a theorem of Lazarsfeld \cite[Theorem~4.1]{Laz84} to the singular case.

\begin{theorem}\label{thm:projective}
Let $X$ be a normal projective variety of positive dimension over an algebraically closed field $k$ of characteristic $0$. Then for any surjective morphism $f\colon\PP^n\to X$, there exist a weighted projective space $\PP(a_0,\ldots,a_n)$ and a factorization of $f$
\[\PP^n\xrightarrow{g}\PP(a_0,\ldots,a_n)\xrightarrow{q}X\]
such that
\begin{enumerate}
\item $g$ is finite and surjective, and
\item $q$ is the quotient by a finite group $G$ acting freely in codimension one on $\PP(a_0,\ldots,a_n)$, and $q^{-1}(X_{\reg})\to X_{\reg}$ is the universal finite \'etale cover.
\end{enumerate}
When $k=\CC$, we also have $G\simeq\pi_1(X_{\reg})$.
\end{theorem}

\begin{corollary}
Let $X$ be a normal projective variety over an algebraically closed field of characteristic $0$. Then there exists a surjective morphism $\PP^n\to X$ if and only if $X$ is the quotient of a weighted projective space by a finite group $G$ acting freely in codimension one.
\end{corollary}

This proves a generalization of \cite[Conjecture~2]{GPZ} in all dimensions. Note that the relation between Theorem~\ref{thm:main} and \cite[Conjecture~2]{GPZ} was already discussed in \cite{Gurjar}.

Our proof of Theorem~\ref{thm:projective} is motivated by the affine cone construction in \cite[Theorem~1]{GPZ}. The key is to apply Lemma~\ref{lem:quasi} at the vertex of the affine cone over $X$, which also proves a generalization Theorem~\ref{thm:gpz} of \cite[Conjecture~1]{GPZ}.

\subsection{Equidimensional morphisms}

Using a Bertini-type argument, we also have the following generalization of Theorem~\ref{thm:main} to equidimensional morphisms. Recall that a morphism $\pi\colon X\to Y$ is \emph{equidimensional} if each irreducible component of the scheme-theoretic fiber $X_y$ over each $y\in Y$ has dimension $\dim X-\dim Y$.

\begin{corollary}\label{cor:fib}
Let $\pi\colon X\to Y$ be an equidimensional surjective morphism of normal varieties over a field $k$ of characteristic $0$. Assume that $X$ has quotient singularities. Then $Y$ has quotient singularities.
\end{corollary}

For a related result on the descent of singularities of klt type, see \cite[Corollaries~2.9 and~A.2]{Zhuang}. See also \cite[Question~1.1]{Murayama} for a general question in this direction.

An important consequence of Corollary~\ref{cor:fib} is the description of the bases of Lagrangian fibrations. Recall that a compact hyper-K\"ahler manifold $X$ is a simply connected compact K\"ahler manifold with $\mathrm H^{2,0}(X)=\CC\sigma$ for a holomorphic symplectic form $\sigma$. Combining Corollary~\ref{cor:fib} with \cite[Theorem~1.2]{Liu2026} (see also \cite{Kim2026}), we get:

\begin{corollary}\label{cor:lagrangian}
Let $X$ be a compact hyper-K\"ahler manifold of dimension $2n$. If $\pi\colon X\to B$ is a Lagrangian fibration onto a normal variety, then $B\simeq\PP^n$.
\end{corollary}

We also prove that the bases of certain Fano-type fibrations are smooth. For example, combining Theorem~\ref{thm:main} with the arguments in \cite[Proposition~(1.3)]{AW}, we prove a generalized form of \cite[Conjecture~(1.5)]{AW} in all dimensions:

\begin{corollary}[{A special case of Theorem~\ref{thm:base-smooth}}]\label{cor:contract}
Let $\pi \colon X\to Y$ be a projective equidimensional surjective morphism of complex normal varieties with connected fibers. Assume that $X$ is smooth and $\chi(F,\cO_F)=\pm 1$ for a smooth closed fiber $F$ of $\pi$. Then $Y$ is smooth.
\end{corollary}

In particular, by the Kawamata--Viehweg vanishing theorem, Corollary~\ref{cor:contract} applies when there is a $\QQ$-divisor $\Delta$ on $X$ with $(X,\Delta)$ klt and $-K_X-\Delta$ $\pi$-nef and $\pi$-big, i.e.~when $\pi$ is a weak log Fano fibration.

Our results can be used to study general properties of fibers as well. For instance, we have the following interesting consequence:

\begin{corollary}\label{cor:fiber}
Let $\pi\colon X\to Y$ be an equidimensional surjective morphism of normal varieties over a field $k$ of characteristic $0$. Assume that $X$ has quotient singularities. Then $X_y$ is Cohen--Macaulay for each $y\in Y$. Moreover, if $X$ is smooth, then for each $y\in Y$, the following are equivalent.

\begin{enumerate}
    \item $Y$ is smooth at $y$.

    \item $X_y$ is a local complete intersection.

    \item $X_y$ is Gorenstein at some point.
\end{enumerate}
\end{corollary}

\subsection{The Russian conjecture}

Let $G$ be a connected algebraic group over an algebraically closed field $k$ of characteristic $0$ and $V$ be a finite dimensional representation of $G$ over $k$. Let $\pi\colon V\to\Spec (k[V]^G)$ be the quotient morphism. We say that the representation $V$ is \emph{equidimensional} if $k[V]^G$ is finitely generated over $k$ and $\pi$ is equidimensional. We say that $V$ is \emph{cofree} if $k[V]$ is free over $k[V]^G$.

A classical problem in invariant theory is to determine when the ring of invariants $k[V]^G$ is a polynomial ring, or equivalently, when the quotient $\Spec (k[V]^G)$ is an affine space. Such a representation is called \emph{coregular}. For reductive groups, it is well known that a representation is cofree if and only if it is both coregular and equidimensional.

It is therefore natural to ask whether the equidimensionality of the quotient morphism alone implies the coregularity of the representation. For finite groups, the quotient morphism is always equidimensional, and the answer is given by Chevalley--Shephard--Todd theorem. Surprisingly, when $G$ is connected, the following well-known conjecture predicts that equidimensionality alone suffices.


\medskip
\noindent\textbf{Russian conjecture \cite{Popov76,Kac80,MFK}.} \emph{Every equidimensional representation of a connected complex algebraic group is cofree.}
\medskip

Popov--Vinberg \cite[\S8.7]{PV94} suggested that the Russian conjecture might follow from a general result in commutative algebra. Later, Gurjar \cite[\S3]{Gurjar} observed that Theorem~\ref{thm:main} implies the Russian conjecture for connected complex reductive groups. Following a similar idea, we resolve the Russian conjecture in full generality.

\begin{corollary}\label{cor:russian}
The Russian conjecture holds for any connected algebraic group over an algebraically closed field of characteristic $0$.
\end{corollary}

We actually prove a stronger result Theorem~\ref{thm:russian}, without assuming the finite generation of $k[V]^G$ and holds for $\mathrm{char}(k)>0$.

\medskip

\subsection{Outline of the proof}

Let $R$ be the strict henselization of a local ring of $Y$ in Theorem~\ref{thm:scheme}. We write \[X\times_Y\Spec R=\coprod_{i=1}^t\Spec S_i,\] where each $S_i$ is a regular local domain. We choose a finite Galois extension $M/\Frac (R)$ containing all $\Frac (S_i)$, and let $T$ be the integral closure of $R$ in $M$. By normality, we have
$$R=T^{\Gal(M/\Frac (R))}\quad \text{and}\quad S_i=T^{\Gal(M/\Frac (S_i))}.$$

Motivated by the proof of \cite[Th\'eor\`eme~$2'$]{Serre68}, we take $N$ to be the smallest normal subgroup of $\Gal(M/\Frac (R))$ containing all $\Gal(M/\Frac (S_i))$. Setting $R'\coloneqq T^N$ and $G\coloneqq \Gal(M/\Frac (R))/N$, we have $R=(R')^G\subseteq R'\subseteq S_i$. The key point is to prove that $R'$ is regular.

Observe that $N$ is generated by the conjugates of the $\Gal(M/\Frac (S_i))$, whose invariant rings are regular. Moreover, since
\[\deg(f)=|G|\sum_{i=1}^t[N:\Gal(M/\Frac (S_i))]\in R^\times,\]
after reordering, we may assume that $[N:\Gal(M/\Frac (S_1))]\in R^\times$. Thus, the regularity of $R'=T^N$ follows from Proposition~\ref{prop:join}, which we prove in Section~\ref{sec:regular}. In Section~\ref{sec:factor}, we deduce that $S_i$ is finite free over $R'$. Then, we descend the resulting factorization and the $G$-action to an \'etale neighborhood, proving Theorem~\ref{thm:scheme}. We also apply Lemma~\ref{lem:factor} directly to analytic local rings to prove Theorem~\ref{thm:analytic}.

To prove Proposition~\ref{prop:join}, we adapt the argument in the proof of \cite[Th\'eor\`eme~$1'$]{Serre68}. Here, we use the notation of Proposition~\ref{prop:join}. When $T$ is Cohen--Macaulay, miracle flatness implies that $T$ is flat over each $T^{H_i}$. Consequently, each $H_i$ acts trivially on
\[\Tor_1^R(k,T)\otimes_T\kappa(T),\] 
hence so does $G$. Taking the sum over the cosets of $H_1$ in $G$, we deduce that $\Tor_1^R(k,T^{H_1})=0$. Hence, $T^{H_1}$ is flat over $R$, which implies the regularity of $R$.

In general, the main difficulty is that $T$ need not be Cohen--Macaulay. When $\mathrm{char}(k)=p>0$, we apply Lemma~\ref{lem:lift} to the $p$-completion of an absolute integral closure of $T$. Its flatness over each $T^{H_i}$ follows from \cite[Theorem~5.16]{BhattCM} and approximation by excellent regular local rings \cite{Popescu}. When $\mathrm{char}(k)=0$, we replace $T$ by the $R$-subalgebra generated by all $g(T^{H_i})$. Applying Lemma~\ref{lem:completion} to its normalization, we show that the completion of this subalgebra is a domain. We then use Lefschetz extensions \cite{AS} to transfer the group action and the regularity of the subgroup invariants to positive characteristic, where the result has already been proved.

Finally, in Section~\ref{sec:app}, we discuss several applications.

\subsection{Related work}

For normal complex surface germs, Theorem~\ref{thm:analytic} was proved in \cite{Mumford,Brieskorn}. Beyond dimension $2$, the conjecture was widely open, see \cite{Gurjar} for partial results. Barlet and Magn\'usson \cite{BM} introduced nearly smooth complex spaces and studied their fundamental properties.

Let $f\colon\PP^n\to X$ be as in Theorem~\ref{thm:projective} with $k=\CC$. When $X$ is smooth, Lazarsfeld \cite[Theorem~4.1]{Laz84} proved that $X\simeq\PP^n$, confirming a conjecture of Remmert and Van de Ven \cite{RV61}. When $X$ is a log del Pezzo surface, Gurjar--Pradeep--Zhang \cite[Conjecture~2]{GPZ} predicted that $X\simeq\PP(a,b,c)/G$ with $G\simeq\pi_1(X_{\reg})$. They also observed that this follows from a conjecture on affine cones \cite[Conjecture~1]{GPZ}. The relation between Theorem~\ref{thm:main} and Theorem~\ref{thm:projective} was already suggested in \cite{Gurjar}. By \cite[Theorem~1]{GPZ} and \cite[Theorem~0.2]{Totaro}, every normal Gorenstein projective surface admitting a surjective morphism from $\PP^2$ is isomorphic to $\PP^2/H$ for a finite group $H$.

When $\dim X=4$, Corollary~\ref{cor:lagrangian} is proved in \cite{Huy-Xu,Ou2019}. When $B$ is smooth, this is the theorem of Hwang \cite[Theorem~1.2]{Hwang2008}; see \cite{bakker-schnell,Li-Tosatti} for alternative proofs. When $B$ has isolated quotient singularities, Corollary~\ref{cor:lagrangian} is proved in \cite[Theorem~1.3]{xu-muller}. Later, the manuscript \cite{OAI} announces a proof of Corollary~\ref{cor:lagrangian}, and under the assumption that $B$ has quotient singularities, its proof is simplified and explained in \cite{Liu2026,Kim2026}. The proof in \cite{OAI} that $B$ always has quotient singularities is completely different from the method in the current paper.

Let $\pi\colon X\to Y$ be an equidimensional fibration from a smooth projective variety with $-K_X$ $\pi$-ample. Using an argument due to Fujita, Andreatta--Ballico--Wi\'sniewski \cite[Propositions~1.4 and~1.4.1]{ABW} proved that if $\pi$ is elementary, then $Y$ is smooth whenever $Y$ has quotient singularities or $\dim Y=2$. The assumption that $\pi$ is elementary was removed in \cite{AW,Cas08}. Later, Casagrande \cite{Cas20} extended both results to equidimensional log Fano fibrations. When $\pi$ is elementary and $\dim Y=3$, \cite[Conjecture~(1.5)]{AW} predicted that $Y$ is smooth. See \cite{Ando,Cas08} for some partial results.

The Russian conjecture was formulated by Popov \cite{Popov76} for semisimple groups and extended by Kac \cite{Kac80} to arbitrary connected complex algebraic groups (cf.~\cite[Appendix to Chapter 4]{MFK} and \cite{Nakajima}). See \cite[\S8.7]{PV94} for a survey. It was proved for simple groups by \cite{Popov76,Adamovich}, for irreducible representations of semisimple groups by \cite{Littelmann}, for tori by \cite{Wehlau92}, and for representation spaces of quivers by \cite{VdW04}. According to \cite{Gurjar}, Theorem~\ref{thm:main} implies the Russian conjecture for connected complex reductive groups. For further partial results on the conjecture, see also \cite{Nak94,Nak95,Nak97,Nak11,Nak21,Wehlau93,Panyushev}. In particular, our result gives an affirmative answer to \cite[Problem~3.5]{Nak21}.

After we completed the first draft of this paper, we were informed by Chenyang Xu that Zheng Xu independently obtained Theorem~\ref{thm:main} in \cite{xu2026}. His method is quite different from ours.

\subsection{AI disclosure}

Except for Proposition~\ref{prop:join}, all parts of this paper were completely worked out and written by the author without using any large language model (LLM) tools.

Our initial idea was to build on the ideas of \cite{OAI}, in which a special case of Theorem~\ref{thm:main} was proved. While reading \cite{OAI}, we found that a version of Proposition~\ref{prop:join} would imply the desired result. However, given the seemingly simple and elementary nature of the statement, we suspected that it had either already been established in the literature or has counterexamples. We therefore used LLM tools to search for counterexamples. Unexpectedly, the LLM produced a proof for Proposition~\ref{prop:join} when $R$ is excellent instead (see arXiv version 1). We subsequently verified its proof in detail, rewrote it, and generalized it to strictly henselian $R$ without using any LLM tools.

\subsection{Acknowledgments}
I would like to thank J\'anos Koll\'ar for many comments and useful suggestions that greatly improve this paper. I also would like to thank Shiji Lyu and Chenyang Xu for discussions, and Zheng Xu for sharing his unpublished manuscript.

\section{Regularity of invariant rings}\label{sec:regular}

Throughout this paper, for a local ring $R$, we denote by $\m_R$ its maximal ideal and by $\kappa(R)$ its residue field. We denote by $\widehat R$ its $\m_R$-adic completion. An absolute integral closure is the integral closure of a domain $R$ in an algebraic closure of its fraction field $\Frac(R)$; such a closure is unique up to (noncanonical) isomorphism, commutes with localization, and is denoted $R^+$.

In this section, we prove the following criterion for the regularity of an invariant ring.

\begin{proposition}\label{prop:join}
Let $R$ be a strictly henselian Noetherian local domain with residue field $k$. Let $T$ be a domain finite over $R$ and $G$ a finite group acting on $T$ with $T^G=R$. Suppose that $H_1,\ldots,H_s$ are subgroups of $G$ with $s\geq 1$ such that
\begin{enumerate}
\item $G=\langle H_1,\ldots,H_s\rangle$ and $[G:H_1]\in R^\times$, and
\item $S_i\coloneqq T^{H_i}$ is regular for $1\leq i\leq s$.
\end{enumerate}
Then $R$ is regular.
\end{proposition}

Note that each $S_i\subseteq T$ is finite over $R$. By \stacks{092X}, $T$ and $S_i$ are strictly henselian local domains and $\kappa(T)/k$ is purely inseparable.

We first give a sufficient condition for the regularity of $R$, following the proof of \cite[Th\'eor\`eme~$1'$]{Serre68}.

\begin{lemma}\label{lem:lift}
With the notation and assumptions in Proposition~\ref{prop:join}, suppose that there exist a local ring $B$ and a local homomorphism $j\colon T\to B$ such that
\begin{enumerate}
\item $B$ is flat over each $S_i$, and
\item for each $g\in G$, there exists $\widetilde g\in\Aut_R(B)$ inducing $\id_{\kappa(B)}$ and satisfying $\widetilde g\circ j=j\circ g$.
\end{enumerate}
Then $R$ is regular.
\end{lemma}

\begin{proof}
Let $\iota_i\colon S_i\hookrightarrow T$ be the inclusion and let $\alpha$ be the composition
\[\Tor_1^R(k,T)\xrightarrow{\Tor_1^R(k,j)}\Tor_1^R(k,B)\longrightarrow\Tor_1^R(k,B)\otimes_B\kappa(B).\]
Since $B$ is flat over each $S_i$, we have
\[\Tor_1^R(k,S_i)\otimes_{S_i}B\xrightarrow{\ \sim\ }\Tor_1^R(k,B).\]
Tensoring with $\kappa(B)$ over $B$, we see that $\alpha\circ\Tor_1^R(k,\iota_i)$ induces an isomorphism
\begin{equation}\label{eq:res}
\Tor_1^R(k,S_i)\otimes_{S_i}\kappa(B)\xrightarrow{\ \sim\ }\Tor_1^R(k,B)\otimes_B\kappa(B).
\end{equation}

We fix $h\in H_i$ and choose $\widetilde h$ as in (b). Since $\widetilde h$ fixes every element in $j(S_i)$, the map $\Tor_1^R(k,\widetilde h)$ corresponds to $1\otimes\widetilde h$ under the first isomorphism. As $\widetilde h$ acts trivially on $\kappa(B)$, the induced map on $\Tor_1^R(k,B)\otimes_B\kappa(B)$ is the identity. Thus, $\widetilde h\circ j=j\circ h$ gives
\[\alpha\circ\Tor_1^R(k,h)=\alpha.\]
Since $G=\langle H_1,\ldots,H_s\rangle$, functoriality of $\Tor_1^R(k,-)$ gives $\alpha\circ\Tor_1^R(k,g)=\alpha$ for all $g\in G$.

Now, we consider the $R$-linear map
\[\tau\colon S_1\to T,\qquad a\longmapsto\sum_{gH_1\in G/H_1}g(a).\]
As $S_1=T^{H_1}$, the sum is independent of the choice of coset representatives and lies in $T^G=R$. Since $\Tor_1^R(k,R)=0$, we obtain
\[\begin{aligned}
0&=\alpha\circ\Tor_1^R(k,\tau)\\
 &=\sum_{gH_1\in G/H_1}\alpha\circ\Tor_1^R(k,g)\circ\Tor_1^R(k,\iota_1)\\
 &=[G:H_1]\,\alpha\circ\Tor_1^R(k,\iota_1).
\end{aligned}\]
From the assumption $[G:H_1]\in R^\times$, we see that the isomorphism \eqref{eq:res} for $i=1$ is the zero map. Hence,
\[\Tor_1^R(k,S_1)\otimes_{S_1}\kappa(B)=0.\]
Since $\kappa(B)$ is a field extension of $\kappa(S_1)$, we have $\Tor_1^R(k,S_1)\otimes_{S_1}\kappa(S_1)=0$. As $\Tor_1^R(k,S_1)$ is a finite $S_1$-module, Nakayama's lemma gives $\Tor_1^R(k,S_1)=0$. Therefore, $R\to S_1$ is flat by \stacks{00MK}. Since $S_1$ is regular, so is $R$ by \stacks{00OF}.
\end{proof}

\begin{remark}\label{rmk:simple-proof}
\emph{When $T$ is Cohen--Macaulay, we may take $B=T$, $j=\id_T$ and $\widetilde g=g$ in Lemma~\ref{lem:lift}. Indeed, $T$ is finite free over each $S_i$ by miracle flatness \stacks{00R4}, and $G$ acts trivially on $\kappa(T)$ since $\kappa(T)/k$ is purely inseparable.}
\end{remark}

\subsection{Positive residue characteristic}\label{sec:positive}

We first prove Proposition~\ref{prop:join} under the assumption $\mathrm{char}(k)=p>0$. To this end, we need to remove the excellence assumption in the local case of \cite[Theorem~5.16]{BhattCM}.

\begin{lemma}\label{lem:flat}
Let $S$ be a regular local ring of residue characteristic $p>0$. Then the $p$-completion $\varprojlim_n S^+/p^nS^+$ of $S^+$ is faithfully flat over $S$.
\end{lemma}

\begin{proof}
Set $B\coloneqq \varprojlim_n S^+/p^nS^+$. By \stacks{05GG}, we have $B/p^nB=S^+/p^nS^+$ for every $n\geq 1$. Since $p\in\m_S$, we have $B/\m_SB=S^+/\m_SS^+\neq 0$ by lying over. Thus, by \stacks{0912}, it suffices to show that $S^+/p^nS^+$ is flat over $S/p^nS$ for every $n\geq 1$.

Since $S^+$ is a domain, either $p=0$ in $S^+$ or multiplication by $p$ is injective. Thus, its derived $p$-completion agrees with its $p$-completion by \stacks{0BKG}. Therefore, when $S$ is excellent, the statement follows from the faithful flatness of $B$ over $S$ by \cite[Theorem~5.16]{BhattCM}.

In general, by \cite[Corollary~3.10]{Popescu}, we may write $S$ as a filtered colimit of excellent regular local rings $S_{\mu}$ with local transition and structure maps. Let $E\subseteq S^+$ be a finite $S$-subalgebra. By \cite[Tags~\stag{05N9}, \stag{01ZO} and~\stag{07RR}]{Stacks}, the finite surjective morphism $\Spec (E)\to\Spec (S)$ descends to a finite surjective morphism $\Spec (D)\to\Spec (S_{\mu})$ for some index $\mu$ so that $E=D\otimes_{S_\mu}S$. Choose a prime $\q\subseteq D$ over $(0)\subseteq S_\mu$. Since $\Spec(E/\q E)\to\Spec (S)$ is surjective by base change and $E$ is a domain finite over $S$, there exists a prime of $E$ containing $\q E$ lying over $(0)\subseteq S$. However, the only such prime is $(0)$. Thus, $\q E=0$. Hence, replacing $D$ by $D/\q$, we may assume that $D$ is a domain and $S_\mu\subseteq D$.

Thus, $D^+=S_{\mu}^+$ and the map $D\to S^+$ extends to $S_{\mu}^+\to S^+$ by \cite[\S4.3]{Epstein}. Consequently, the inclusion $E\hookrightarrow S^+$ factors as
\[E=D\otimes_{S_{\mu}} S\longrightarrow S_{\mu}^+\otimes_{S_{\mu}} S \longrightarrow S^+.\]
Therefore, after modulo $p^n$, the natural map $E/p^nE\to S^+/p^nS^+$ factors as
\[E/p^nE\longrightarrow(S_\mu^+/p^nS_\mu^+)\otimes_{S_\mu/p^nS_\mu}S/p^nS \longrightarrow S^+/p^nS^+.\]
By the excellent case, the middle term is flat over $S/p^nS$. Hence, for any $S/p^nS$-module $M$, the natural map 
\[\Tor_1^{S/p^nS}(E/p^nE,M)\longrightarrow \Tor_1^{S/p^nS}(S^+/p^nS^+,M)\] is zero. Since $S^+=\varinjlim_E E$ where $E$ runs over all finite $S$-subalgebras $S\subset E\subset S^+$, we obtain $$\Tor_1^{S/p^nS}(S^+/p^nS^+,M)=0$$ by \stacks{0BNF}. Thus, the desired flatness of $S^+/p^nS^+$ over $S/p^nS$ follows.
\end{proof}

\begin{proof}[Proof of Proposition~\ref{prop:join} when $\mathrm{char}(k)=p>0$]
Since $R\subseteq S_i\subseteq T$ are finite extensions, we have $R^+=S_i^+=T^+$. Set
\[B\coloneqq\varprojlim_n T^+/p^nT^+\]
and let $j\colon T\to B$ be the natural map. By \stacks{092X}, $T^+$ is local and $\kappa(T^+)/k$ is purely inseparable. Since the transition maps are local and surjective, $B$ is local with $\kappa(B)=\kappa(T^+)$ and $j$ is local. Moreover, $B$ is flat over each $S_i$ by Lemma~\ref{lem:flat}.

Now, for each $g\in G$, we choose an extension of $g$ to an automorphism of $\overline{\Frac(T)}$. It preserves $T^+$ and induces $\widetilde g\in\Aut_R(B)$ with $\widetilde g\circ j=j\circ g$. Since $\kappa(B)/k$ is purely inseparable, $\widetilde g$ acts trivially on $\kappa(B)$. Then the result follows from Lemma~\ref{lem:lift}.
\end{proof}

\subsection{Zero residue characteristic}\label{sec:zero}
Now, we treat the case $\mathrm{char}(k)=0$ by using \cite{AS} to reduce to the case $\mathrm{char}(k)>0$. We first show that we may assume that $\widehat T$ is a domain.

\begin{lemma}\label{lem:completion}
Let $R$ be a strictly henselian Noetherian normal local domain containing $\QQ$ with fraction field $F$. Let $R\subseteq S_i$ be finite extensions with $S_i$ regular local for $1\leq i\leq s$, where $s\geq 1$. Let $M$ be the compositum of the fields $\Frac(S_i)$ in an algebraic closure of $F$. If $T$ is the integral closure of $R$ in $M$, then $\widehat T$ is a normal domain.
\end{lemma}

\begin{proof}
By \cite[Tags~\stag{032L}, \stag{092X} and~\stag{07N9}]{Stacks}, $T$ is finite over $R$ and local, and $\widehat T=T\otimes_R\widehat R$ and $\widehat S_i=S_i\otimes_R\widehat R$. Moreover, by \cite[Example~2.1]{Bhatt12}, $\widehat R$ is a direct summand of the regular local ring $\widehat S_1$, hence a normal domain.

By \cite[Tags~\stag{0BM4} and~\stag{0EB9}]{Stacks}, $\widehat T$ is reflexive over $\widehat R$. Since $M/F$ is finite separable, 
\[\widehat T\otimes_{\widehat R}\Frac(\widehat R) \simeq M\otimes_F \Frac(\widehat R)\]
is a finite product of fields by \stacks{00U3}. Since $\widehat T$ is torsion-free over $\widehat R$, this product is the total ring of fractions of $\widehat T$. Thus, by \cite[Tags~\stag{0AVB} and~\stag{030C}]{Stacks}, it suffices to show that $T\otimes_R\widehat R_\q$ is normal for every height one prime $\q$ of $\widehat R$.

Fix such a prime $\q$ and set $\p=\q\cap R$. Since $\widehat R$ is normal, $\widehat R_\q$ is a discrete valuation ring. Moreover, $\mathrm{ht}(\p)\leq 1$ by flatness, so $R_\p$ is either a field or a discrete valuation ring. If $A\coloneqq \widehat R_\q/\m_{R_\p} \widehat R_\q$ is reduced, then $R_\p\to \widehat R_\q$ is regular since its fibers are regular of characteristic zero. Thus, $T\otimes_R \widehat R_\q$ is normal by \cite[Tags~\stag{07C1} and~\stag{0C22}]{Stacks}.

Otherwise, both $R_\p$ and $\widehat R_\q$ are discrete valuation rings. Set $U_i\coloneqq S_i\otimes_R \kappa(R_\p)$. Since $S_i\otimes_R \widehat R_\q$ is a one dimensional localization of the regular ring $\widehat S_i$, every local ring of
\[U_i\otimes_{\kappa(R_\p)} A=(S_i\otimes_R \widehat R_\q)/\m_{R_\p}(S_i\otimes_R \widehat R_\q)\]
is a quotient of a discrete valuation ring. As the ideals of such a quotient are totally ordered by inclusion, any two square zero elements have zero product. Choose $0\neq a\in A$ with $a^2=0$. For any $u\in U_i$ with $u^2=0$, we have
\[u\otimes a=(u\otimes 1)(1\otimes a)=0,\]
so $u=0$. Thus, $U_i$ is reduced.

Since $S_i$ is normal, $S_i\otimes_R R_\p$ is the integral closure of $R_\p$ in $\Frac(S_i)$. As $U_i$ is reduced and $\mathrm{char}(\kappa(R_\p))=0$, each $\Frac(S_i)/F$ is unramified with respect to $R_\p$ in the sense of \stacks{09E9}. Hence, so is $M/F$ by \stacks{0EXR}. Therefore, $T\otimes_R R_\p$ is finite \'etale over $R_\p$ by \stacks{00U6}. By base change, $T\otimes_R\widehat R_\q$ is finite \'etale over $\widehat R_\q$, hence normal by \stacks{033C}.
\end{proof}

\begin{proof}[Proof of Proposition~\ref{prop:join} when $\mathrm{char}(k)=0$]
Since $S_1\cap\Frac(R)=T^G=R$ and $S_1$ is normal, so is $R$. Let $T_0\subseteq T$ be the $R$-subalgebra generated by $g(S_i)$ for all $g\in G$ and $1\leq i\leq s$. Thus, $\Frac(T_0)$ is the compositum of all $\Frac(g(S_i))$. Clearly, $T_0$ is stable under $G$, $T_0^G=R$, and $T_0^{H_i}=S_i$. Applying Lemma~\ref{lem:completion} to regular local rings $g(S_i)$, we see that the completion of the normalization of $T_0$ is a domain. Since completion is exact on finite $R$-modules, $\widehat{T_0}$ is also a domain. Thus, replacing $T$ by $T_0$, we may assume that $\widehat T$ is a domain.

Following \cite[\S1]{AS}, we denote by $\ulim_w A_w$ the ultraproduct of a family of rings $(A_w)_{w\in W}$ with respect to an ultrafilter on $W$. A property holds for \emph{almost all} $w$ if the set of such $w$ belongs to the ultrafilter.

Since $k$ is algebraically closed, $\kappa(T)=k$. By \cite[Remark~4.26 and Proposition~4.27]{AS}, we may choose absolutely normalizing Lefschetz extensions 
\[\mathfrak{D}(R)=\ulim_w R_w\quad \text{and} \quad \mathfrak{D}(T)=\ulim_w T_w\] associated with $R\hookrightarrow T$ such that
\[\mathfrak{D}(T)\simeq \mathfrak{D}(R)\otimes_R T.\]
Here, $R_w\to T_w$ are finite local homomorphisms of complete Noetherian local rings with the same algebraically closed residue field of positive characteristic for almost all $w$ by \cite[\S\S5.1, 5.6 and Proposition~5.7]{AS}. Since $\widehat T$ is a domain and $k$ is algebraically closed, $T_w$ is a domain for almost all $w$ by \cite[\S5.16 and Theorem~5.17]{AS}.

We choose a finite set of generators $b_1,\ldots,b_r$ of $T$ as an $R$-module permuted by $G$. Write $b_j=\ulim_w b_{j,w}$ and denote by $\sigma_g$ the permutation induced by $g\in G$. Thus, the action of $g$ on $\mathfrak D(T)$ is given by
\[\sum_{j=1}^r a_jb_j\longmapsto\sum_{j=1}^r a_jb_{\sigma_g(j)}\]
for $a_1,\ldots,a_r\in\mathfrak D(R)$. Note that the assertion that these formulas define a $G$-action by $\mathfrak D(R)$-algebra automorphisms is first order. Therefore, by \L o\'s's theorem \cite[\S1]{AS}, the corresponding formulas define a $G$-action on $T_w$ over $R_w$ for almost all $w$.

Since taking invariants commutes with flat base change by \stacks{0BRH}, we have $\mathfrak D(T)^G=\mathfrak D(R)$ and $\mathfrak D(T)^{H_i}=\mathfrak D(R)\otimes_R S_i$. Thus, $T_w^G=R_w$ for almost all $w$ and
\[\ulim_w T_w^{H_i}=\mathfrak D(R)\otimes_R S_i.\]

By \cite[Theorem~5.2]{AS}, $\dim R_w=\dim R$ for almost all $w$, hence $\dim T_w^{H_i}=\dim R$. Since $S_i$ is regular of dimension $\dim R$ and
\[(\mathfrak D(R)\otimes_R S_i)/\m_{S_i}(\mathfrak D(R)\otimes_R S_i)\simeq\mathfrak D(R)/\m_R\mathfrak D(R)\]
is a field by \cite[Corollary~4.32]{AS}, the maximal ideal of $\mathfrak D(R)\otimes_R S_i$ is generated by $\dim R$ elements. By \L o\'s's theorem, the same holds for $T_w^{H_i}$ for almost all $w$. Thus, $T_w^{H_i}$ is regular for almost all $w$.

Since $[G:H_1]\in R_w^\times$ for almost all $w$, applying the positive residue characteristic case of Proposition~\ref{prop:join} to $R_w\subseteq T_w$, we conclude that $R_w$ is regular for almost all $w$. Hence, $R$ is regular by \cite[Theorem~5.2]{AS}.
\end{proof}

\section{Factorization of finite morphisms}\label{sec:factor}

In this section, we prove Theorems~\ref{thm:main}, \ref{thm:scheme}, and~\ref{thm:analytic}. Motivated by the proof of \cite[Th\'eor\`eme~$2'$]{Serre68}, we first construct the factorization over a strictly henselian local ring.

\begin{lemma}\label{lem:factor}
Let $R$ be a strictly henselian Noetherian normal local domain with fraction field $F$. Let $R\subseteq S_i$ be finite extensions with $S_i$ regular local and $L_i\coloneqq\Frac (S_i)$ separable over $F$ for $1\leq i\leq t$. Assume that $\sum_i[L_i:F]\in R^\times$. Then there exist a regular local domain $R'$ finite over $R$ and a finite group $G$ acting faithfully on $R'$ such that
\begin{enumerate}
\item $(R')^G=R$, and
\item each $R\hookrightarrow S_i$ factors through a finite free extension $R'\hookrightarrow S_i$ of rank $[L_i:F]/|G|$.
\end{enumerate}
\end{lemma}

\begin{proof}
We choose a finite Galois extension $M/F$ containing the $L_i$. Let $T$ be the integral closure of $R$ in $M$. Since $R$ is Noetherian and normal and $M/F$ is separable, $T$ is finite over $R$ by \stacks{032L}.

We set $H\coloneqq\Gal(M/F)$, $K_i\coloneqq\Gal(M/L_i)$, and
\[N\coloneqq\langle hK_i h^{-1}\mid h\in H,\ 1\leq i\leq t\rangle.\]
By normality, we have $T^H=R$ and $T^{K_i}=S_i$. Set $R'\coloneqq T^N$ and $G\coloneqq H/N$. Then $R'$ is a finite extension of $R$, hence strictly henselian local by \stacks{092X}. Since $R'$ is the integral closure of $R$ in $M^N$, we have $\Frac(R')=M^N$. Thus, $G$ acts faithfully on $R'$ with $(R')^G=R$.

Since $[L_i:F]=[H:K_i]=|G|[N:K_i]$, we have
\[|G|\sum_i[N:K_i]=\sum_i[L_i:F]\in R^\times.\]
Thus, $|G|\in R^\times$ and, after reordering, we may assume that $[N:K_1]\in R^\times$ since $R$ is local. Moreover, $T^{hK_ih^{-1}}=h(S_i)$ is regular for all $h\in H$ and all $i$. Therefore, applying Proposition~\ref{prop:join} to the action of $N$ on $T$ and the subgroups $hK_i h^{-1}$, we see that $R'=T^N$ is regular.

Finally, $K_i\subseteq N$ gives $R'\subseteq S_i$. As $\dim S_i=\dim R'$, miracle flatness \stacks{00R4} implies that $S_i$ is finite free over $R'$ of rank $[L_i:M^N]=[L_i:F]/|G|$.
\end{proof}

Now, we treat the general case by passing to the strict henselization.

\begin{proof}[Proof of Theorem~\ref{thm:scheme}]
We fix a geometric point $\bar y$ over $y\in Y$. Let $R$ be the strict henselization of $\cO_{Y,y}$ at $\bar y$. By \cite[Tags~\stag{06LJ} and~\stag{06DI}]{Stacks}, $R$ is a strictly henselian Noetherian normal local domain. Set $F\coloneqq\Frac(R)$.

Shrinking $Y$ if necessary, we may assume that $Y=\Spec (A)$ and $X=\Spec (B)$. By \cite[Tags~\stag{04GH} and~\stag{05WR}]{Stacks}, we have
\[S\coloneqq B\otimes_A R=\prod_{i=1}^t S_i,\]
where each $S_i$ is a strict henselization of a local ring of $X$, hence regular by \stacks{06LN}. Since $B$ is torsion-free over $A$ and $A\to R$ is flat, $S$ is torsion-free over $R$ by \stacks{0AXM}. In particular, $R\hookrightarrow S_i$ for every $i$.

Since $\deg(f)$ is invertible on $Y$, the extension $K(X)/K(Y)$ is separable. Hence,
\[\prod_i\Frac (S_i)=S\otimes_R F\simeq K(X)\otimes_{K(Y)}F\]
is finite \'etale of dimension $\deg(f)$ over $F$. In particular, $\sum_i[\Frac (S_i):F]=\deg(f)\in R^\times$. By Lemma~\ref{lem:factor}, we obtain $R'\hookrightarrow S$ and $G$ with $(R')^G=R$ and $S\simeq (R')^r$ as $R'$-modules, where $r\,|G|=\deg(f)$.

By \stacks{04HX}, $R$ is the filtered colimit of the rings $R_0$ of affine \'etale neighborhoods $U=\Spec (R_0)$ of $\bar y$. Set $S_0\coloneqq B\otimes_A R_0$. By \stacks{05N7}, after refining $U$, we may descend $R'$ as a finite module, together with its multiplication and unit, the $G$-action, the map $R'\to S$, and the isomorphism $S\simeq(R')^r$ and its inverse. Therefore, we obtain a finite $R_0$-algebra $R'_0$ with a $G$-action and an $R_0$-algebra map $R'_0\to S_0$ making $S_0$ free of rank $r$ over $R'_0$.

Let $u\in U$ be the image of $\bar y$. Then $R$ is also the strict henselization of $\cO_{U,u}$ at $\bar y$ by \stacks{04KF}. By faithful flatness \stacks{07QM}, we have
\[R'_0\otimes_{R_0}\cO_{U,u}\hookrightarrow R'_0\otimes_{R_0}R=R'.\]
Moreover, taking invariants commutes with flat base change by \stacks{0BRH}. Thus, $R_0\to(R'_0)^G$ becomes an isomorphism over $R$, hence also at $u$. The kernel of $R'_0\to R'$ and the kernel and cokernel of $R_0\to(R'_0)^G$ are finite $R_0$-modules vanishing at $u$. Thus, after shrinking $U$, we have $R'_0\hookrightarrow R'$ and $(R'_0)^G=R_0$.

It follows that $V\coloneqq\Spec (R'_0)$ is integral and $q\colon V\to U$ is the quotient by $G$. The action is faithful since its base change to $R$ is faithful. Finally, $X\times_Y U=\Spec (S_0)$ is regular since it is \'etale over $X$. As $g\colon X\times_Y U\to V$ is faithfully flat, $V$ is regular by \stacks{00OF}.
\end{proof}

Now, Theorem~\ref{thm:main} can be deduced immediately from Theorem~\ref{thm:scheme}.

\begin{proof}[Proof of Theorem~\ref{thm:main}]
By replacing $X$ and $Y$ by suitable \'etale neighborhoods, we may assume that $X$ is smooth. In the factorization of Theorem~\ref{thm:scheme}, $X\times_Y U$ is smooth over $k$ and $g$ is faithfully flat. Thus, $V$ is smooth over $k$ by \stacks{05AX}. Moreover, $|G|\in k^\times$ since $|G|\mid\deg(f)$.
\end{proof}

We end this section by applying Lemma~\ref{lem:factor} to analytic local rings to prove Theorem~\ref{thm:analytic}.

\begin{proof}[Proof of Theorem~\ref{thm:analytic}]
We assume that $X$ is nearly smooth adn fix $x\in X$. After shrinking $X$ if necessary, we choose a proper finite surjective holomorphic map $f\colon V\to X$ from a connected complex manifold $V$. For any $v\in f^{-1}(x)$, the local homomorphism
\[R\coloneqq\cO_{X,x}\longrightarrow S\coloneqq\cO_{V,v}\]
is finite by \cite[I, Proposition~1.70]{GLS}. Since $V$ is connected and $f$ is finite and surjective, we have $\dim S=\dim V=\dim_x X=\dim R$. Thus, the map is injective since $R$ is a domain.

By \cite{Artin}, $R$ is strictly henselian. Moreover, $S$ is regular, $\Frac (S)/\Frac (R)$ is separable, and $[\Frac (S):\Frac (R)]\in R^\times$. By Lemma~\ref{lem:factor}, there exist a regular local ring $R\subseteq R'\subseteq S$ finite over $R$ and a finite group $G$ acting faithfully on $R'$ with $(R')^G=R$.

As the finite local $R$-algebra $R'$ has residue field $\CC$, it is analytic by \cite{Artin}. Since $R'$ is regular of dimension $d=\dim_x X$, it is the local ring of the smooth germ $(\CC^d,0)$ by \cite[I, Proposition~1.48]{GLS}. Therefore, the action on $R'$ induces a faithful holomorphic action on this germ by \cite[I, Remark~1.47.1(2)]{GLS}.

By \cite[Satz~2.1 and Lemma~2.2]{Brieskorn}, we may choose coordinates in which $G\subseteq\GL_d(\CC)$ acts linearly, and
\[\cO_{\CC^d/G,\bar 0}\simeq\cO_{\CC^d,0}^G\simeq(R')^G=R.\]
Thus, we get $(X,x)\simeq(\CC^d/G,\bar 0)$ by \cite[I, Remark~1.47.1(2)]{GLS}. The converse follows from the definition.
\end{proof}

\section{Applications}\label{sec:app}

In this section, we discuss several applications of our results. 

We first deduce a useful consequence of Lemma~\ref{lem:factor}. We say that a finite extension of normal domains is \emph{quasi-\'etale} if it is \'etale over an open subset whose complement has codimension at least two.

\begin{lemma}\label{lem:quasi}
Let $R$ be a strictly henselian Noetherian normal local domain. Let $R\subseteq T$ be a finite extension with $T$ regular local and $[\Frac(T):\Frac(R)]\in R^\times$. Then there exist a regular local ring $R\subseteq C\subseteq T$ and a finite group $G$ acting faithfully on $C$ such that
\begin{enumerate}
\item $C^G=R$ and $G$ acts freely in codimension one on $\Spec (C)$, and
\item $T$ is finite free over $C$ of rank $[\Frac(T):\Frac(R)]/|G|$.
\end{enumerate}
\end{lemma}

\begin{proof}
Since $\Frac(T)/\Frac(R)$ is separable, by Lemma~\ref{lem:factor}, there exist a regular local ring $R\subseteq B\subseteq T$ and a finite group $H$ acting faithfully on $B$ such that $R=B^H$ and $|H|$ divides $[\Frac(T):\Frac(R)]$.

Let $N$ be the normal subgroup of $H$ generated by the elements $h\in H$ such that $1-h$ has rank at most one on $\m_B/\m_B^2$. Since $\kappa(B)/\kappa(R)$ is purely inseparable, $H$ acts trivially on $\kappa(B)$. Then $C\coloneqq B^N$ is regular by \cite[Th\'eor\`eme~$1'$]{Serre68}. Moreover, by the lemma in the proof of \cite[Th\'eor\`eme~$2'$]{Serre68}, the induced action of $G\coloneqq H/N$ on $\Spec (C)$ is free in codimension one.

Clearly, $C^G=R$ and $G$ acts faithfully on $C$. Finally, miracle flatness implies that $T$ is finite free over $C$ of rank $[\Frac(T):\Frac(R)]/|G|$.
\end{proof}

\subsection{Images of projective spaces}

In this subsection, we prove Theorem~\ref{thm:projective}. We fix an algebraically closed field $k$ of characteristic $0$.

In \cite[Theorem~1]{GPZ} (see also \cite[Theorem~1]{Gurjar}), Gurjar--Pradeep--Zhang pass from a surjective morphism $\PP^2\to V$ to a $\CC^{\times}$-equivariant finite morphism $\CC^3\to T$ onto the affine cone $T$ over $V$ and factor it through the quasi-universal cover of $T$. In the following, we prove Theorem~\ref{thm:projective} by adapting this argument and the reduction of Conjecture~2 to Conjecture~1 in \cite[\S6]{GPZ}. To obtain such an equivariant factorization in arbitrary dimension, we first prove a graded version of Lemma~\ref{lem:quasi}.

\begin{lemma}\label{lem:graded}
Let $k[x_0,\ldots,x_n]$ be a polynomial ring graded so that $\deg(x_i)>0$ for each $i$. Let $R\subseteq k[x_0,\ldots,x_n]$ be a normal graded $k$-subalgebra such that $k[x_0,\ldots,x_n]$ is finite over $R$. Then there exist algebraically independent homogeneous polynomials $$y_0,\ldots,y_n\in k[x_0,\ldots,x_n]$$ and a finite group $H$ of graded automorphisms of $k[y_0,\ldots,y_n]$ such that $R=k[y_0,\ldots,y_n]^H$ and $H$ acts freely in codimension one on $\Spec (k[y_0,\ldots,y_n])$.
\end{lemma}

\begin{proof}
Set $B\coloneqq k[x_0,\ldots,x_n]$. Let $\widehat R$ and $\widehat B$ be the completions at $R_+$ and $B_+$, respectively. By \stacks{00IS}, $R$ is finitely generated over $k$, hence $\widehat R$ is normal. As $\sqrt{R_+B}=B_+$, we have $\widehat B=B\otimes_R\widehat R$ by \stacks{07N9}. Applying Lemma~\ref{lem:quasi}, we get
\[\widehat R=C^H\subseteq C\subseteq\widehat B,\]
where $C$ is a regular local domain and $H$ acts freely in codimension one on $\Spec (C)$.

Since $\Frac(\widehat B)/\Frac(\widehat R)$ is finite separable and every normal intermediate ring is the integral closure of $\widehat R$ in its fraction field, there are only finitely many normal intermediate rings. As $k^\times$ has no nontrivial finite quotient, its action on $\widehat B$ preserves $C$. Moreover, from $H=\Aut_{\widehat R}(C)$, we see that conjugation induces a homomorphism $k^\times\to\Aut(H)$, which is again trivial. Thus, the actions of $k^\times$ and $H$ on $C$ commute.

Set $S\coloneqq C\cap B$. For any $c=\sum_{j\geq 0}c_j\in C$ with $c_j\in B_j$, since $C$ is $k^\times$-stable, we have
\[\sum_{j=0}^{m\max_i\deg(x_i)-1}t^jc_j\in C+B_+^m\widehat B\]
for every $t\in k^\times$ and $m>0$. By the linear independence of characters \stacks{0CKL}, we obtain
\[c_j\in\bigcap_{m>j}(C+B_+^m\widehat B)=C,\]
where the equality follows from $\sqrt{R_+B}=B_+$ and Krull's intersection theorem \stacks{00IP} applied to the finite $\widehat R$-module $\widehat B/C$. In particular, $C$ is closed in $\widehat B$, so any convergent sum of elements of $C$ lies in $C$. Thus, we get 
\[C=\prod_{j\geq 0}(C\cap B_j)\quad \text{and} \quad S=\bigoplus_{j\geq 0}(C\cap B_j).\]
Since $H$ commutes with $k^\times$, it preserves each weight space $C\cap B_j$, hence acts on $S$ by graded automorphisms. As $S$ is finite over $R$, by \cite[Proposition~4.5.6]{AT18}, we have $\widehat S=\prod_{j\geq 0}S_j=C$ and
\[S^H=B\cap\widehat R=B\cap\prod_{j\geq 0}R_j=R.\]
In particular, we have
\[\dim_k S_+/S_+^2=\dim_k\m_C/\m_C^2=\dim C=n+1.\]
Thus, by \cite[Tags~\stag{0EKB} and~\stag{07Z4}]{Stacks}, homogeneous lifts $y_0,\ldots,y_n$ of a basis of $S_+/S_+^2$ generate $S$ over $k$ and are algebraically independent by dimension. In particular, $S=k[y_0,\ldots,y_n]$.

Finally, for each $1\ne h\in H$, the fixed loci of $h$ on $\Spec(S)$ and $\Spec(C)$ are defined by the same linear forms $h(y_i)-y_i$, hence have the same codimension. Thus, $H$ acts freely in codimension one on $\Spec(S)$.
\end{proof}

Using this lemma, we prove a generalization of \cite[Conjecture~1]{GPZ}. We say that a $k^\times$-action on an affine variety $X$ is \emph{good} if, after replacing $t$ by $t^{-1}$ if necessary, the induced grading on $k[X]$ satisfies $k[X]=\bigoplus_{j\geq 0}k[X]_j$ and $k[X]_0=k$.

\begin{theorem}\label{thm:gpz}
Let $X$ be a normal affine variety with a good $k^\times$-action. Assume that there exists a proper surjective morphism $f\colon\A^n\to X$ which is equivariant for some $k^\times$-action on $\A^n$. Then $f$ admits a $k^\times$-equivariant factorization
\[\A^n\xrightarrow{g}Y\coloneqq \A^n\xrightarrow{q}X\]
such that
\begin{enumerate}
\item $g$ is finite and surjective, and $Y$ admits a good linear $k^\times$-action,

\item $q$ is the quotient by a finite subgroup $H\subseteq\GL_n(k)$ commuting with $k^\times$ and acting freely in codimension one on $Y$.
\end{enumerate}
Moreover, $H\simeq\pi_1^{\mathrm{\acute et}}(X_{\reg})$ and $|H|$ divides $\deg(f)$. When $k=\CC$, we also have $H\simeq\pi_1(X_{\reg})$. In particular, if $X_{\reg}$ is simply connected, then $X$ is equivariantly isomorphic to $\A^n$ with a good linear $k^\times$-action.
\end{theorem}

\begin{proof}
Set $R\coloneqq k[X]$ and let $B$ be the coordinate ring of $\A^n$. Since the $k^\times$-action on $X$ is good, after replacing $t$ by $t^{-1}$ if necessary, we have $R=\bigoplus_{j\geq 0}R_j$ with $R_0=k$. As $f$ is finite, $B$ is a finite graded $R$-module. Thus, the grading on $B$ is bounded below, hence nonnegative as $B$ is a domain. Moreover, $\dim_k B_0<\infty$, so $B_0=k$.

Choosing homogeneous lifts of a basis of $B_+/B_+^2$ as in the proof of Lemma~\ref{lem:graded}, we get $B=k[x_1,\ldots,x_n]$ with $\deg(x_i)>0$ for each $i$. By Lemma~\ref{lem:graded} and its proof, we obtain
\[R=k[y_1,\ldots,y_n]^H\subseteq k[y_1,\ldots,y_n]\subseteq B,\]
where $y_1,\ldots,y_n$ are homogeneous and $H$ acts linearly on their $k$-span. Thus, we get the desired $k^\times$-equivariant factorization
\[\A^n\xrightarrow{g}Y\coloneqq\Spec(k[y_1,\ldots,y_n])\xrightarrow{q}X.\]
In particular, $|H|=\deg(q)\mid\deg(f)$.

By purity, $q$ is \'etale over $X_{\reg}$. Since $\codim_Y(Y\setminus q^{-1}(X_{\reg}))\geq 2$, by \cite[Exp.~X, Corollaire~3.3]{SGA1}, we have
\[\pi_1^{\mathrm{\acute et}}(q^{-1}(X_{\reg}))\simeq\pi_1^{\mathrm{\acute et}}(Y)=1.\]
When $k=\CC$, we also have $\pi_1(q^{-1}(X_{\reg}))=1$ by \cite[Fact~1.2]{Nori}. Thus, $q^{-1}(X_{\reg})\to X_{\reg}$ is the universal finite \'etale cover with Galois group $H$.
\end{proof}

\begin{proof}[Proof of Theorem~\ref{thm:projective}]
We choose a projectively normal embedding $X\subseteq\PP^m$ and let $T$ be the affine cone over $X$. Write $f=[f_0:\cdots:f_m]$ with $f_i\in B_d$, where $B\coloneqq k[x_0,\ldots,x_n]$ and $d>0$. Since $k[T]\simeq k[f_0,\ldots,f_m]$ and $\sqrt{(f_0,\ldots,f_m)}=B_+$, by \cite[Lemma~3.7.1]{DK}, we get a finite surjective $k^\times$-equivariant morphism $\A^{n+1}\to T$, where $k^\times$ acts on $T$ with weight $d$.

By Theorem~\ref{thm:gpz}, we have a $k^\times$-equivariant factorization
\[\A^{n+1}\longrightarrow V\coloneqq\A^{n+1}\xrightarrow{p}T=V/H.\]
Let $a_0,\ldots,a_n$ be the weights of the $k^\times$-action on $V$. After taking $\Proj$, we get a factorization into finite surjective morphisms
\[\PP^n\xrightarrow{g}\PP(a_0,\ldots,a_n)\xrightarrow{q}X=\PP(a_0,\ldots,a_n)/G,\]
where $G\coloneqq\im(H\to\Aut(\PP(a_0,\ldots,a_n)))$.

Since $p$ is \'etale in codimension one and $T\setminus\{0\}\to X$ is smooth, the composition
\[\alpha\colon V\setminus\{0\}\longrightarrow\PP(a_0,\ldots,a_n)\xrightarrow{q}X\]
is smooth in codimension one. Thus, $G$ acts freely in codimension one and $q$ is \'etale over $X_{\reg}$ by purity.

Moreover, since $\alpha$ has one-dimensional fibers, $\alpha^{-1}(X_{\reg})$ has complement of codimension at least two in $V$. As in the proof of Theorem~\ref{thm:gpz}, $\alpha^{-1}(X_{\reg})$ is simply connected in the \'etale topology and, when $k=\CC$, also in the classical topology. Since its projection onto $q^{-1}(X_{\reg})$ has geometrically irreducible generic fiber, the same holds for $q^{-1}(X_{\reg})$ by \cite[Proposition~2.9, (2.9.1)]{Kol93}. Thus, $q^{-1}(X_{\reg})\to X_{\reg}$ is the universal finite \'etale cover with Galois group $G$.
\end{proof}

\subsection{Equidimensional morphisms}

We now prove Corollary~\ref{cor:fib} and~\ref{cor:fiber} and Theorem~\ref{thm:base-smooth} concerning bases and fibers of equidimensional morphisms.

\begin{proof}[{Proof of Corollary~\ref{cor:fib}}]
We fix a closed point $y\in Y$ and set $r=\dim X-\dim Y$. Choose an \'etale morphism $U\to X$ whose image meets $X_y$ such that $U=V/G$ for a smooth variety $V$ and a finite group $G$. Since $V\to U$ is finite and open, the composite $V\to U\to X\to Y$ is equidimensional. Thus, replacing $X$ by $V$, we may assume that $X$ is smooth.

Choose a closed point $x$ in the smooth locus of $(X_y)_{\mathrm{red}}$, which is nonempty since the base field is perfect. By \stacks{00NR}, we may choose $t_1,\ldots,t_r\in\m_{X,x}$ forming part of a regular system of parameters of $\cO_{X,x}$ whose images form a regular system of parameters of $\cO_{(X_y)_{\mathrm{red}},x}$.

By \stacks{00NQ}, after representing $t_i$ by functions near $x$, their common zero locus $Z$ is regular at $x$ of dimension $\dim Y$. After shrinking around $x$, we may assume that $Z$ is smooth of pure dimension $\dim Y$. Moreover, $x$ is an isolated point of $Z_y$.

By \stacks{02LO}, there exist a connected \'etale neighborhood $U\to Y$ of $y$ and a nonempty open and closed subscheme $W\subseteq Z\times_Y U$ finite over $U$. Since $W$ is \'etale over $Z$, it is smooth of pure dimension $\dim U$. Thus, every irreducible component of $W$ dominates $U$ by finiteness and dimension. Applying Theorem~\ref{thm:main} to any such component, we conclude that $U$ has quotient singularities.
\end{proof}

\begin{proof}[{Proof of Corollary~\ref{cor:fiber}}]
As in the proof of Corollary~\ref{cor:fib}, we may assume that $X$ is smooth. By Corollary~\ref{cor:fib}, $Y$ has quotient singularities. Let $p\colon\cY\to Y$ be the canonical smooth Deligne--Mumford stack in the sense of \cite{FMN}. Since $\pi$ is equidimensional, by \cite[Theorem~4.6]{FMN}, there exists a lift $g\colon X\to\cY$ with $p\circ g=\pi$. Hence, $g$ is flat and has local complete intersection fibers.

We fix $y\in Y$. After base change to an algebraic closure of $\kappa(y)$, we may assume that $k$ is algebraically closed and $y\in Y(k)$. By \cite[Corollary~6.4]{BV}, $(Y,y)$ and $(V/G,\bar 0)$ have a common \'etale neighborhood for a finite dimensional $k$-vector space $V$ and a finite subgroup $G\subseteq\GL(V)$ acting freely in codimension one. Since formation of the canonical stack commutes with \'etale base change, we have $\cY_y\simeq[\Spec (A)/G]$, where $A\coloneqq k[V]\otimes_{k[V]^G}k$ and $k[V]^G\to k$ is evaluation at the origin.

Note that $X_y\times_{\cY_y}\Spec (A)\to X_y$ is surjective and \'etale, and $X_y\times_{\cY_y}\Spec (A)\to\Spec (A)$ is flat with local complete intersection fibers. Since $A$ is Artinian, $X_y\times_{\cY_y}\Spec (A)$ is Cohen--Macaulay, and so is $X_y$.

Now, we assume (c). Then $X_y\times_{\cY_y}\Spec (A)$ is Gorenstein at some point. As $A$ is local, it is Gorenstein by \stacks{0BJL}. Thus, $k[V]^G$ is a polynomial ring by \cite[Theorem~1.1 and Remark~4.5]{DW}. Hence, $Y$ is smooth at $y$.

Finally, (a) implies (b) since $p$ is an isomorphism over the smooth locus of $Y$, and clearly (b) implies (c).
\end{proof}

For a complex variety $X$ and a closed point $x\in X$, we denote by $\pi_1^{\loc}(X,x)$ its local fundamental group. When $X$ has quotient singularities, $X$ is smooth at $x$ if and only if $\pi_1^{\loc}(X,x)$ is trivial.

Our next application relates $\pi_1^{\loc}$ of the base of a fibration to its smooth fibers. We use a stacky version of the argument in \cite[Proposition~(1.3)]{AW}.

\begin{theorem}\label{thm:base-smooth}
Let $\pi\colon X\to Y$ be a projective equidimensional surjective morphism of complex varieties with $X$ smooth and $Y$ normal. Let $F$ be a smooth closed fiber of $\pi$. For each closed point $y\in Y$, there exists a closed subscheme $Q_y\subseteq X_y$ with $(Q_y)_{\mathrm{red}}=(X_y)_{\mathrm{red}}$ such that $Q_y$ is a local complete intersection in $X$ and the following hold.
\begin{enumerate}
    \item $\chi(F,\cE|_F)=|\pi_1^{\loc}(Y,y)|\chi(Q_y,\cE|_{Q_y})$ for every vector bundle $\cE$ on $X$.

    \item $[F]=|\pi_1^{\loc}(Y,y)|[Q_y]$ in $\mathrm H_{2(\dim X-\dim Y)}(X,\ZZ)$.
\end{enumerate}
Moreover, if $\pi$ has connected fibers, then there is a surjection
\[\pi_1((X_y)_{\mathrm{red}})\twoheadrightarrow \pi_1^{\loc}(Y,y).\]
In particular, $Y$ is smooth if $\chi(F,\cE|_F)=\pm1$ for a vector bundle $\cE$ on $X$.
\end{theorem}

\begin{proof}
By Corollary~\ref{cor:fib}, $Y$ has quotient singularities. As in the proof of Corollary~\ref{cor:fiber}, let $p\colon\cY\to Y$ be the canonical smooth Deligne--Mumford stack and $g\colon X\to\cY$ be the flat projective lift of $\pi$.

For each closed point $y\in Y$, we choose a lift $\wt y\colon\Spec\CC\to\cY$ and set $Z_y\coloneqq X\times_{\cY}\Spec\CC$ and $Q_y\coloneqq X\times_{\cY}(\cY_y)_{\mathrm{red}}$. By \cite[Corollary~6.4]{BV}, we have $(\cY_y)_{\mathrm{red}}\simeq BG$ for a finite group $G$ acting linearly on $\CC^{\dim Y}$ and freely in codimension one, with $(Y,y)\simeq(\CC^{\dim Y}/G,\bar 0)$ analytically. Thus, $G\simeq\pi_1^{\loc}(Y,y)$.

In particular, $Z_y\to Q_y$ is a finite \'etale $G$-torsor and $(Q_y)_{\mathrm{red}}=(X_y)_{\mathrm{red}}$. Moreover, $Q_y\hookrightarrow X$ is a regular immersion since it is the flat pullback of the regular immersion $BG\hookrightarrow\cY$.

We write $a_y\colon Z_y\to X$ for the natural morphism and claim that both
\[\chi(Z_y,a_y^*\cE)\quad\text{and}\quad (a_y)_*[Z_y]\]
are independent of $y$. Indeed, it suffices to check this after passing to connected affine \'etale charts $V\to\cY$. Set $\wt X\coloneqq X\times_{\cY}V$ and let $h\colon\wt X\to V$ be the projection. Then the first assertion follows from \stacks{0B9T}. For the second, since $h$ is proper and flat, the class of each scheme-theoretic fiber $\wt X_v$ is Poincar\'e dual to the pullback of the class of $v$ in $\mathrm H_c^{2\dim V}(V,\ZZ)$ by \cite[\S19.1 and Theorem~19.2]{Fulton}. Thus, $[\wt X_v]$ is also independent of $v$, proving the claim.

We write $F=X_s$ for a closed point $s\in Y_{\mathrm{reg}}$, hence $Z_s\simeq F$. Therefore, by \cite[Proposition~1.1.28]{Laz}, we obtain
\[\chi(F,\cE|_F)=\chi(Z_s,a_s^*\cE)=\chi(Z_y,a_y^*\cE)=|G|\chi(Q_y,\cE|_{Q_y})\]
and $[F]=(a_y)_*[Z_y]=|G|[Q_y]$.

If $\pi$ has connected fibers, then $Z_y$ is connected by Stein factorization. Thus, the connected $G$-cover $(Z_y)_{\mathrm{red}}\to (X_y)_{\mathrm{red}}$ gives the desired surjection.

Finally, if $\chi(F,\cE|_F)=\pm1$, then $\pi_1^{\loc}(Y,y)$ is trivial for every closed $y\in Y$ by (a). Hence, $Y$ is smooth.
\end{proof}


\subsection{The Russian conjecture}

In this subsection, we prove a stronger version of the Russian conjecture (cf.~Theorem~\ref{thm:russian}), following ideas from \cite[\S3]{Gurjar}.

Let $G$ be a connected algebraic group over an algebraically closed field $k$ and $V$ be a finite dimensional $G$-representation. For each $i\geq 0$, let $k[V]_i^G$ be the space of $G$-invariant homogeneous polynomials of degree $i$ on $V$. 

Let $\pi\colon V\to\Spec (k[V]^G)$ be the quotient morphism. We define the \emph{null cone} $\cN\subset V$ of the representation $V$ by $\cN\coloneqq \pi^{-1}(\pi(0))$. Set-theoretically, we have 
\[\cN=\{v\in V\mid f(v)=0\text{ for every }i>0\text{ and every }f\in k[V]_i^G\}.\]

\begin{theorem}\label{thm:russian}
Set $d\coloneqq\operatorname{trdeg}_k\Frac(k[V]^G)$. Assume that 

\begin{itemize}
    \item $\codim_V\cN=d$, and

    \item when $\mathrm{char}(k)=p>0$, there exists a $d$-dimensional linear subspace $L\subseteq V$ such that $L\cap\cN=\{0\}$ set-theoretically and $p\nmid[k(L):\Frac(k[V]^G)]$.
\end{itemize}

Then there exist algebraically independent $G$-invariant homogeneous polynomials $f_1,\ldots,f_d$ such that $k[V]^G=k[f_1,\ldots,f_d]$ and $k[V]$ is free over $k[V]^G$.
\end{theorem}

\begin{proof}
When $\mathrm{char}(k)>0$, let $L$ be as in the assumption. Otherwise, since $\codim_V\cN=d$, a general $d$-dimensional linear subspace $L\subseteq V$ satisfies $L\cap\cN=\{0\}$ set-theoretically.

We write $A\coloneqq k[V]^G$, $A_j\coloneqq k[V]_j^G$, and $A_+\coloneqq\bigoplus_{j>0}A_j$. Since $L\cap\cN=\{0\}$, we see that $k[L]/A_+k[L]$ is finite dimensional over $k$. Thus, $k[L]$ is finite over $A$ by \cite[Lemma~3.7.1]{DK}. Comparing transcendence degrees, we see that the restriction $A\to k[L]$ is injective. Hence, $A$ is finitely generated over $k$ by \stacks{00IS}.

Let $R$, $S$ and $T$ be the completions of $A$, $k[V]$ and $k[L]$ at the images of the origin, respectively. Since $G$ acts linearly on $V$, we have
\[R=\prod_{j\geq 0}A_j=S^G.\]
In particular, $R$ is normal. Since the origin is the only point of $L$ over $A_+$, by \stacks{07N9}, we have $T=k[L]\otimes_A R$. Thus,
\[[\Frac(T):\Frac(R)]=[k(L):\Frac(A)]\in R^\times\]
and there exists a regular local ring $R\subseteq C\subseteq T$ finite quasi-\'etale over $R$ by Lemma~\ref{lem:quasi}.

Let $U\subseteq\Spec (R)$ be the open subset over which $\Spec (C)\to\Spec (R)$ is \'etale, and let $W$ be its inverse image in $\Spec (S)$. Thus, we have
\[\codim_{\Spec (S)}(\Spec (S)\setminus W)\geq 2.\]
Since $S$ is regular and strictly henselian, every finite \'etale cover of $W$ is trivial by purity. Hence, a section of $\Spec (C)\times_{\Spec (R)}W\to W$ induces an $R$-embedding
\[C\hookrightarrow\Gamma(W,\cO_W)=S,\]
where the equality follows from \stacks{031T}.

Since $C$ is integral over $R=S^G$, we see that the orbit $G\cdot c$ is finite for any $c\in C$, hence a singleton by the connectedness of $G$. Since $G$ preserves the grading, each homogeneous component $c_i$ of $c$ lies in $k[V]_i^G$. It follows that $C=R$ and $R$ is regular.

In particular, we have $\dim_k A_+/A_+^2=\dim_k\m_R/\m_R^2=d$. Let $f_1,\ldots,f_d$ be homogeneous lifts of a basis of $A_+/A_+^2$. By \cite[Tags~\stag{0EKB} and~\stag{07Z4}]{Stacks}, we have $A=k[f_1,\ldots,f_d]$. Thus, $f_1,\ldots,f_d$ are algebraically independent by dimension.

Since $A_+=(f_1,\ldots,f_d)A$ and $\codim_V\cN=d$, we have
\[\mathrm{ht}((f_1,\ldots,f_d)k[V])=d.\]
As $k[V]$ is Cohen--Macaulay, $f_1,\ldots,f_d$ form a homogeneous regular sequence in $k[V]$. Thus, $k[V]$ is free over $A=k[f_1,\ldots,f_d]$ by \cite[Proposition~2.6.3(c)]{DK}.
\end{proof}

\begin{proof}[{Proof of Corollary~\ref{cor:russian}}]
Let $V$ be an equidimensional representation of a connected algebraic group $G$ over an algebraically closed field $k$ of characteristic $0$ and $\pi\colon V\to\Spec (k[V]^G)$ be the quotient morphism. Since $\cN=\pi^{-1}(\pi(0))$, by equidimensionality, we have
\[\codim_V\cN=\dim k[V]^G=\operatorname{trdeg}_{k}\Frac(k[V]^G).\]
Thus, the assertion follows from Theorem~\ref{thm:russian}.
\end{proof}

\end{document}